\documentclass[11pt]{amsart}
\usepackage{amsmath,amssymb,amsthm,booktabs}
\usepackage[margin=1in]{geometry}
\usepackage[hidelinks]{hyperref}

\newtheorem{theorem}{Theorem}[section]
\newtheorem{proposition}[theorem]{Proposition}
\newtheorem{lemma}[theorem]{Lemma}
\newtheorem{corollary}[theorem]{Corollary}
\newtheorem{mainthm}{Theorem}

\theoremstyle{definition}
\newtheorem{definition}[theorem]{Definition}
\newtheorem{remark}[theorem]{Remark}

\newtheorem*{hyp}{Hypothesis $(\mathrm{H}_q)$}

\newcommand{\F}{\mathbb{F}}
\newcommand{\A}{\mathbb{A}}
\newcommand{\PP}{\mathbb{P}}
\newcommand{\Fb}{\overline{\F}_q}
\newcommand{\pp}{\mathfrak{p}}

\newcommand{\m}{\mathfrak{m}}
\newcommand{\cO}{\mathcal{O}}
\newcommand{\Tr}{\mathrm{Tr}}
\renewcommand{\top}{\mathrm{top}}
\DeclareMathOperator{\height}{ht}

\title[Differential 4-Uniformity of Perturbations of the Inverse Function]{On the Differential 4-Uniformity of Polynomial Perturbations of the Inverse Function
}
\author{Marco Calderini}
\address{Department of Mathematics, University of Trento}
\email{marco.calderini@unitn.it}
\date{}

\begin{document}

\begin{abstract}
Let $q=2^m$ and let $g\in\F_q[x]$ be a non-affine polynomial. Leander and Rodier proved that $x^{-1}+g(x)$ is APN on only finitely many extensions of $\F_q$. We prove an analogous statement for differential uniformity $\le4$ when the relevant degree is odd. Let $d$ be the degree of $g$ after its affine part is removed. If $d\ge5$ is odd and the curve $\{(x^d+y^d+z^d+(x+y+z)^d)/((x+y)(x+z)(y+z))=0\}$ has an absolutely irreducible component defined over $\F_q$, then $x^{-1}+g(x)$ has differential uniformity at least $6$ as soon as $q>20\,((d+1)(d-3))^{13/3}$. The component condition always holds when $d$ is neither a Gold nor a Kasami--Welch number, and for these exceptional degrees it holds when $\gcd(k,m)\ge2$. The proof combines the geometric criterion of Aubry and Rodier with a decomposition of the associated surface and an analysis of its section at infinity. For $d\le5$ the problem reduces to equations of degree at most three in one variable. This allows us to decide differential $4$-uniformity in all these cases: we determine the differential uniformity of $x^{-1}+bx^3$ and of $x^{-1}+ax^5$ exactly for every $m\ge3$, and we obtain explicit bounds for the mixed perturbation $x^{-1}+ax^5+bx^3$. In particular, we show that $x^{-1}+ax^5$ is differentially $4$-uniform for every odd $m\ge3$ and every $a\ne0$, while every function $x^{-1}+ax^5+bx^3$ with $b\ne0$, and every function $x^{-1}+bx^3$, has differential uniformity at least $6$ for $m\ge4$.
\end{abstract}

\maketitle

\section{Introduction}\label{sec:intro}

%\subsection{Differential uniformity and the inverse function}
Let $q=2^m$. We denote by $\F_q$ the finite field with $q$ elements, by $\F_q^*$ its multiplicative group, and by
\[
\Tr:\F_q\to\F_2,\qquad \Tr(z)=z+z^2+z^{2^2}+\dots+z^{2^{m-1}},
\]
the absolute trace; it is $\F_2$-linear and satisfies $\Tr(z^2)=\Tr(z)$. 
Any function $f$ from $\F_q$ to itself can be represented as a univariate polynomial of degree at
most $q-1$, that is
$$
f(x)=\sum_{i=0}^{q-1}a_ix^i,\quad \text{with }a_i\in\F_q.$$
For a function $f:\F_q\to\F_q$, the \emph{differential uniformity} of $f$ is
\[
\delta(f)=\max_{\alpha\in\F_q^*,\ \beta\in\F_q}\#\{x\in\F_q:\ f(x+\alpha)+f(x)=\beta\},
\]
a notion introduced by Nyberg \cite{Ny} to measure the resistance of a substitution box to differential cryptanalysis \cite{BS}. Since in characteristic $2$ solutions occur in pairs $\{x,x+\alpha\}$, $\delta(f)$ is even and $\delta(f)\ge2$. Functions with $\delta(f)=2$ are called \emph{almost perfect nonlinear} (APN), and $f$ is \emph{differentially $4$-uniform} if $\delta(f)\le4$.

The inverse function $x\mapsto x^{-1}$ (with $0\mapsto0$), which is represented by the monomial $x^{q-2}$, is APN when $m$ is odd and differentially $4$-uniform when $m$ is even \cite{Ny}. It is the basis of the AES substitution box \cite{DR}, and it has become the starting point of a large number of constructions of differentially $4$-uniform permutations in even dimension, where no APN permutation is known except in dimension six \cite{BDMW}. Most of these constructions modify the inverse function by a secondary construction. The \emph{switching method} of Edel and Pott \cite{EP} was applied to the inverse function by Qu, Tan, Tan and Li \cite{QTTL}, who considered functions $x^{-1}+\Tr(R(x^{-1}))$ for suitable ``preferred'' functions $R$; necessary and sufficient conditions for such functions to be differentially $4$-uniform were given by Chen, Deng, Zhu and Qu \cite{CDZQ}. Other approaches permute the inverse function \cite{TCT} or modify it on subfields or on suitable subsets \cite{PT,ZHS}; see also \cite{Ca} and the references therein. Perturbations of the inverse function by \emph{polynomials} have also been studied: Li and Wang \cite{LW11} and K\"olsch \cite{Ko} studied functions $x^{-1}+L(x)$ with $L$ linearized, and in odd characteristic Pal and St\u{a}nic\u{a} \cite{PS} showed that $x^{p^n-2}+ux^2$ is differentially $4$-uniform for every $u\ne0$.

%\subsection{Exceptional functions}
A second line of research asks which polynomials keep a low differential uniformity on infinitely many extensions of their field of definition. A polynomial is \emph{exceptional APN} if it is APN on infinitely many extensions $\F_{q^n}$. The Gold and Kasami--Welch monomials are exceptional; the classification of exceptional APN monomials, conjectured by Janwa, McGuire and Wilson \cite{JMW}, was completed by Hernando and McGuire \cite{HM}. For polynomials, Rodier \cite{Ro} introduced a geometric approach based on the Lang--Weil estimate, which led to the conjecture of Aubry, McGuire and Rodier \cite{AMR} and to a series of results \cite{AJD,AMR,R4e,R11}. Leander and Rodier \cite{LR} applied this method to rational functions of the form $x^{-1}+g(x)$. They showed that, for a non-affine polynomial $g$, the function $x^{-1}+g(x)$ is APN on only finitely many extensions of $\F_q$ (see also Bartoli, Fatabbi and Ghiandoni \cite{BFG} for general rational functions). Aubry and Rodier \cite{AR} gave a geometric characterization of differentially $4$-uniform functions and deduced that polynomials of degree $2^r-1$ are not differentially $4$-uniform over large fields.

\subsection{Main results}
In this paper we study the differential uniformity of $x^{-1}+g(x)$ from both points of view. 

Recall that $F,F':\F_q\to\F_q$ are \emph{CCZ-equivalent} if an affine permutation of $\F_q^2$ maps the graph of $F$ onto the graph of $F'$, and \emph{EA-equivalent} if $F'=A_1\circ F\circ A_2+A_3$ with $A_1,A_2$ affine permutations and $A_3$ affine. EA-equivalence implies CCZ-equivalence, and the differential uniformity is CCZ-invariant \cite{CCZ}.

In particular, adding an affine polynomial does not change $\delta$, so we write
\[
f(x)=x^{-1}+g_0(x)+A(x),
\]
with $A$ affine and $g_0$ without constant term and without monomials of degree a power of $2$. Let $d=\deg g_0$ and let
\[
P_d(x,y,z)=\frac{x^d+y^d+z^d+(x+y+z)^d}{(x+y)(x+z)(y+z)},
\]
a homogeneous polynomial of degree $d-3$ defining the curve $C_d\subset\PP^2$ of Janwa--Wilson and Rodier.

\begin{hyp}
$P_d$ has an absolutely irreducible factor defined over $\F_q$.
\end{hyp}

\begin{mainthm}\label{thmA}
Let $d\ge5$ be odd, assume $(\mathrm H_q)$, and put $D=(d+1)(d-3)$. If $q>20\,D^{13/3}$, then $\delta(f)\ge6$. In particular this holds if $q>20\,d^{26/3}$.
\end{mainthm}

Hypothesis $(\mathrm H_q)$ always holds when $d$ is neither a Gold number $2^k+1$ nor a Kasami--Welch number $4^k-2^k+1$, by \cite{HM}, and for these exceptional degrees it holds exactly when $\gcd(k,m)\ge2$ (Theorem~\ref{thm:cases}). We obtain the following analogue of \cite[Cor.~2.3]{LR}.

\begin{mainthm}\label{thmB}
Let $g\in\F_{2^m}[x]$ and suppose that $d\ge5$ is odd. Assume that either $d$ is neither a Gold nor a Kasami--Welch number, or $d=2^k+1$ or $d=4^k-2^k+1$ with $k\ge2$ and $\gcd(k,m)\ge2$. Then $x^{2^{mn}-2}+g(x)$ is differentially $4$-uniform on $\F_{2^{mn}}$ for only finitely many $n$.
\end{mainthm}

Theorem~\ref{thmA} does not follow directly from \cite{AR} and \cite{LR}. First, the bounds of \cite[Thm.~12]{AR} concern polynomials whose degree is small compared with $q$, while $x^{-1}+g(x)$ has degree $q-2$ on $\F_q$; the problem becomes accessible only through the identity of \cite{LR}. Second, by the criterion of Aubry and Rodier (Proposition~\ref{prop:AR}), $\delta(f)\le4$ if and only if every $\F_q$-point of a surface $Y\subset\mathbb A^4$ attached to $f$ lies on a union $V$ of seven hyperplanes. Here $Y$ is defined by $F(x,y,z)=F(x,y,t)=0$, with $F=1+xyz(x+y+z)P_{g_0}$ coming from the identity of \cite{LR}, and it always contains the two components $t=z$ and $t=x+y+z$, which lie in $V$. So one has to isolate a different absolutely irreducible component defined over $\F_q$. Third, in \cite{AR} such a component is obtained from a curve at infinity lying in the plane $x+z+t=0$. This curve exists because the cones $P_d(x,y,z)=0$ and $P_d(x,y,t)=0$ coincide on that plane when $d=2^r-1$. This seems special to these degrees: evaluating $P_d(x,y,z)$ and $P_d(x,y,x+z)$ at random points of $\F_{2^{16}}$, we found that for odd $d$ with $5\le d\le69$ they agree only for $d\in\{7,15,31,63\}$; moreover, for odd $d$ with $9\le d\le21$ and $d\ne15$, the only planes $t=\epsilon_1x+\epsilon_2y+\epsilon_3z$ ($\epsilon_i\in\F_2$) on which the two cones coincide are $t=z$ and $t=x+y+z$, which lie in $V$. For $x^{-1}+g$, the set cut out at infinity by the leading forms of the equations of $Y$ is not a curve, since these forms have the common factor $xy$. We therefore work along the plane $\Pi=\{x=u=0\}$, where the factor $x$, which comes from the inverse function, makes the curve $C_d$ appear; its multiplicity is controlled by a local argument (Section~\ref{sec:component}), and the results of \cite{HM} make every odd non-exceptional degree accessible.

Theorem~\ref{thmB} is narrower than its APN counterpart \cite{LR}, which holds for every non-affine $g$. Even degrees $d$ and exceptional degrees with $\gcd(k,m)=1$ are not covered; for even $d$ every component of $C_d$ is multiple, and our argument does not apply (see Section~\ref{sec:remarks}).

For $d\le5$ the geometric method gives no information ($d=3$) or requires $m$ even and $q$ large ($d=5$). For these degrees we give direct proofs, which decide differential $4$-uniformity in all cases.

\begin{mainthm}\label{thmC}
Let $b\in\F_q^*$. Then $\delta(x^{q-2}+bx^3+A(x))\le6$ for all $m$, with equality for all $m\ge4$; for $m=3$ it equals $4$.
\end{mainthm}

\begin{mainthm}\label{thmD}
Let $a\in\F_q^*$.
\begin{enumerate}
\item $\delta(x^{q-2}+ax^5+A(x))\le6$; it equals $4$ if $m\ge3$ is odd, and $6$ if $m\ge6$ is even. For $m=4$ it equals $4$ if $a$ is a cube in $\F_{16}^*$ and $6$ otherwise.
\item If $b\in\F_q^*$ and $m\ge4$, then $6\le\delta(x^{q-2}+ax^5+bx^3+A(x))\le8$.
\end{enumerate}
\end{mainthm}

Theorem~\ref{thmD}(1) provides, for every odd $m\ge3$, a family of differentially $4$-uniform functions $x^{-1}+ax^5$, $a\in\F_q^*$. It shows that the condition $\gcd(k,m)\ge2$ for exceptional degrees in Theorem~\ref{thmB} cannot be removed: $d=5=2^2+1$ is a Gold number with $k=2$, and for $m$ odd the function $x^{-1}+ax^5$ is differentially $4$-uniform on every extension of odd degree. Thus, unlike the functions covered by Theorem~\ref{thmB}, the functions $x^{-1}+ax^5$ keep differential uniformity $4$ on infinitely many extensions, and this is the main interest of the family. To the best of our knowledge, this family has not appeared in the literature. These functions are CCZ-inequivalent to the inverse function for every $m\ge3$ except $m=4$, where $x^{-1}+ax^5$ is EA-equivalent to $x^{-1}$ when $a$ is a cube (Proposition~\ref{prop:ccz}).

\subsection{Method}
By the criterion of Aubry and Rodier, $\delta(f)\ge6$ as soon as a certain surface $Y\subset\A^4$ has a rational point outside seven hyperplanes. Unlike the APN case treated in \cite{LR}, $Y$ is never absolutely irreducible: it always contains two copies of the Leander--Rodier surface, which correspond to trivial configurations. We split these off (Lemma~\ref{lem:inv}) and show that the residual surface meets the hyperplane at infinity $u=0$, in the plane $\{x=u=0\}$, along a linear copy of the curve $C_d$ (Lemma~\ref{lem:key}). A local computation along an $\F_q$-component of $C_d$ shows that exactly one component of the residual surface passes through it, with multiplicity one; Frobenius then fixes this component, and the Lang--Weil estimate of Cafure and Matera finishes the proof. For $d\le5$ the equation $f(x)+f(x+\alpha)=\beta$ depends on $x$ only through $w=x(x+\alpha)$ and becomes an equation of degree at most three in $w$; Theorems~\ref{thmC} and~\ref{thmD} follow from a trace argument and classical Weil bounds for character sums.

\subsection{Organization}
Section~\ref{sec:background} recalls the algebraic background. Section~\ref{sec:criterion} recalls the criterion of Aubry and Rodier. Section~\ref{sec:variety} introduces the surface attached to $x^{-1}+g$ and its decomposition. Section~\ref{sec:infinity} studies its section at infinity. Section~\ref{sec:component} constructs the absolutely irreducible component, and Section~\ref{sec:count} proves Theorems~\ref{thmA} and~\ref{thmB}. Section~\ref{sec:small} treats $d=3$ and $d=5$. 
Some computational results are provided in Section~\ref{sec:comp}. Section~\ref{sec:remarks} concludes with open problems.

\section{Algebraic background}\label{sec:background}

We recall the notions used in Sections~\ref{sec:infinity}--\ref{sec:count}; standard references are \cite{AM,Ha}. Throughout, $k=\Fb$, all rings are commutative and Noetherian, and a \emph{variety} is a closed subset of $\A^n(k)$ or $\PP^n(k)$ defined by polynomial equations, not necessarily irreducible.

\subsection{Irreducibility and fields of definition}
A variety is \emph{irreducible} if it is not the union of two proper closed subsets; every variety is uniquely a finite union of maximal irreducible closed subsets, its \emph{irreducible components}. A variety defined by equations with coefficients in $\F_q$ is \emph{absolutely irreducible} if it is irreducible over $k$. Unless stated otherwise, components are taken over $k$. A variety $Z\subset\A^n$ is \emph{defined over $\F_q$} if its ideal is generated by polynomials with coefficients in $\F_q$. The Frobenius map $\sigma(x_1,\dots,x_n)=(x_1^q,\dots,x_n^q)$ acts on $\A^n(k)$ and on $\PP^n(k)$.

\begin{lemma}[Galois descent]\label{lem:descent}
Since $\F_q$ is perfect, $Z$ is defined over $\F_q$ if and only if $\sigma(Z)=Z$. If $X$ is defined over $\F_q$, then $\sigma(X)=X$ and $\sigma$ permutes the irreducible components of $X$.
\end{lemma}

\subsection{Local rings along a subvariety}
Let $X\subset\A^n$ be defined by an ideal $I$ (not necessarily radical) and let $B=k[x_1,\dots,x_n]/I$. An irreducible closed subset $Z\subset X$ corresponds to a prime ideal $\pp\subset B$.

\begin{definition}\label{def:localring}
The \emph{local ring of $X$ along $Z$} is $\cO_{X,Z}=B_\pp=\{f/g:\ f,g\in B,\ g\notin\pp\}$. Its maximal ideal is $\pp B_\pp$ and its residue field $\kappa(Z)$ is the function field of $Z$. For projective $X$ one uses any affine chart meeting $Z$.
\end{definition}

An element of $\cO_{X,Z}$ is a unit if and only if it does not vanish identically on $Z$; and $\cO_{X,Z}/(f_1,\dots,f_r)$ is the local ring along $Z$ of $X\cap\{f_1=\dots=f_r=0\}$, that is, of the ring $B/(f_1,\dots,f_r)$.

\smallskip
\noindent\textbf{Notation.} If $\varphi:B\to R$ is a ring homomorphism (in our case a localization, possibly followed by a quotient) and $I\subset B$ is an ideal, we write $IR$ for the \emph{extended ideal}, the ideal of $R$ generated by $\varphi(I)$; for $I=(f_1,\dots,f_r)$ we also write $(f_1,\dots,f_r)R$. By abuse of notation, $R/(f_1,\dots,f_r)$ means $R/(f_1,\dots,f_r)R$. Since localization commutes with quotients, $B_\pp/IB_\pp\cong(B/I)_\pp$ for every prime $\pp\supseteq I$. Note that two ideals of $B$ may be different while their extensions to a localization coincide; this happens for instance when generators differ by factors that become units, i.e.\ by functions not vanishing identically on $Z$ (see Step~2 of the proof of Theorem~\ref{thm:comp}).

\begin{remark}\label{rem:nonradical}
We work with $B=k[x_1,\dots,x_n]/I$ for the ideal $I$ generated by the given equations, not with $k[x_1,\dots,x_n]/\sqrt I$. Both rings have the same prime ideals, hence the same irreducible components, but only $B$ records multiplicities; this is what Section~\ref{sec:component} uses.
\end{remark}

\begin{proposition}[{\cite[Lemma~10.26.3, Tag~00ET]{Stacks}, \cite[Ch.~1, Ex.~20 and Prop.~3.11(iv)]{AM}}]\label{prop:minprimes}
The irreducible components of $X$ containing $Z$ are in one-to-one correspondence with the minimal prime ideals of $\cO_{X,Z}$. In particular, if $\cO_{X,Z}$ is a domain, then exactly one irreducible component of $X$ contains $Z$.
\end{proposition}

\subsection{Dimension and regularity}
The \emph{dimension} $\dim R$ of a ring is the supremum of the lengths of chains of prime ideals; the \emph{height} of a prime $\pp$ is $\height\pp=\dim R_\pp$.

\begin{theorem}[Dimension formula {\cite[Thm.~I.1.8A]{Ha}}]\label{thm:codim}
If $X$ is irreducible and $Z\subset X$ is irreducible and closed, then $\dim\cO_{X,Z}=\dim X-\dim Z$.
\end{theorem}

\begin{theorem}[Krull's height Theorem {\cite[Ch.~11]{AM}}]\label{thm:krull}
In a Noetherian ring, a minimal prime over an ideal generated by $r$ elements has height at most $r$. Consequently, if $(R,\m)$ is a Noetherian local ring and $f_1,\dots,f_r\in\m$, then $\dim R/(f_1,\dots,f_r)\ge\dim R-r$, and $\dim R$ is at most the minimal number of generators of $\m$.
\end{theorem}

A Noetherian local ring $(R,\m)$ is \emph{regular} if $\m$ is generated by $\dim R$ elements; a \emph{discrete valuation ring} (DVR) is a regular local ring of dimension $1$.

\begin{proposition}\label{prop:regular}~
\begin{enumerate}
\item A regular local ring is a domain \cite[Lemma~11.23]{AM}.
\item A Noetherian local ring of dimension $1$ with principal maximal ideal is regular, hence a domain, hence a DVR \cite[Prop.~9.2]{AM}.
\end{enumerate}
\end{proposition}

In a DVR with maximal ideal $(\pi)$, every nonzero element can be written uniquely as $u\pi^e$ with $u$ a unit and $e\ge0$; the integer $e$ is its \emph{valuation}, and $\pi$ is a \emph{uniformizer}.

\begin{lemma}\label{lem:dvr}
Let $Q\in k[y,z]$ be irreducible. Then $k[y,z]_{(Q)}$ is a DVR with uniformizer $Q$, and the valuation of a nonzero polynomial $P$ is the exponent of $Q$ in the factorization of $P$.
\end{lemma}

\begin{proof}
Since $k[y,z]$ is a unique factorization domain, $(Q)$ is a prime ideal. Its height is at most $1$ by Theorem~\ref{thm:krull} and at least $1$ because of the chain $0\subsetneq(Q)$, so $\cO=k[y,z]_{(Q)}$ has dimension $1$. Its maximal ideal is generated by $Q$, so $\cO$ is regular of dimension $1$, i.e.\ a DVR with uniformizer $Q$. Finally, write $P=Q^eP'$ with $Q\nmid P'$; then $P'\notin(Q)$ is a unit in $\cO$, so $P$ has valuation $e$.
\end{proof}

\subsection{Degree}
The degree of an irreducible projective variety of dimension $r$ in $\PP^n$ is the number of its intersection points with a general linear subspace of dimension $n-r$; the degree of an affine variety is that of its projective closure, and the degree of a reducible variety is the sum of the degrees of its components \cite{He}.

\begin{theorem}[B\'ezout inequality {\cite{He}}]\label{thm:bezout}
If $X=V(F_1,\dots,F_r)$, the sum of the degrees of the irreducible components of $X$ is at most $\prod_i\deg F_i$. If $H$ is a hyperplane not containing an irreducible variety $X$, then $X\cap H$ has dimension at most $\dim X-1$ and degree at most $\deg X$.
\end{theorem}

\subsection{Point counting}
A key ingredient in our approach is estimating the number of \(\mathbb{F}_q\)-rational points on an algebraic hypersurface $X$. The first general estimate for the number of rational points on an algebraic variety over a finite field was established by Lang and Weil \cite{LW} in 1954. In what follows, we shall make use of the following refinement of their result, due to Cafure and Matera \cite{CM}.
\begin{theorem}\label{thm:pointcount}
Let $X\subset\A^n$ be a variety defined over $\F_q$.
\begin{enumerate}
\item \emph{(Cafure--Matera \cite[Thm.~7.1]{CM}.)} If $X$ is absolutely irreducible of dimension $r>0$ and degree $D_1$, and $q>2(r+1)D_1^2$, then
\[
\big|\#X(\F_q)-q^r\big|\le(D_1-1)(D_1-2)q^{r-1/2}+5D_1^{13/3}q^{r-1}.
\]
\item \emph{(\cite{He}, \cite[Lemma~2.1]{CM}.)} If $X$ has dimension at most $r$ and degree at most $D_1$, then $\#X(\F_q)\le D_1q^r$.
\end{enumerate}
\end{theorem}

\section{The criterion of Aubry and Rodier}\label{sec:criterion}

Let $V\subset\A^4$ be the union of the seven hyperplanes
\[
V:\ (x+y)(x+z)(x+t)(y+z)(y+t)(z+t)(x+y+z+t)=0 .
\]

Aubry and Rodier gave the following geometric characterization for establishing the differential $4$-uniformity of a function $f$.
\begin{proposition}[{\cite[Lemma~2, Thm.~3]{AR}}]\label{prop:AR}
Let $f:\F_q\to\F_q$. Suppose that there are $x_0,x_1,x_2,x_4\in\F_q$ with $(x_0,x_1,x_2,x_4)\notin V$ and
\[
f(x_0)+f(x_1)+f(x_2)+f(x_0+x_1+x_2)=0=f(x_0)+f(x_1)+f(x_4)+f(x_0+x_1+x_4).
\]
Then $\delta(f)\ge6$.
\end{proposition}

\begin{proof}
Put $\alpha=x_0+x_1$, $\beta=f(x_0)+f(x_1)$, $x_3=x_0+x_1+x_2$ and $x_5=x_0+x_1+x_4$. Then $x_{2i}+x_{2i+1}=\alpha$ and $f(x_{2i})+f(x_{2i+1})=\beta$ for $i=0,1,2$. The seven conditions defining the complement of $V$ are exactly the conditions that $x_0,\dots,x_5$ are pairwise distinct; for instance $x_3\ne x_4$ if and only if $x_0+x_1+x_2+x_4\ne0$. Hence $f(x+\alpha)+f(x)=\beta$ has at least six solutions.
\end{proof}

\section{The surface attached to $x^{-1}+g$}\label{sec:variety}

Throughout Sections~\ref{sec:variety}--\ref{sec:count}, $f=x^{q-2}+g_0+A$ as in the introduction, with $g_0=a_dx^d+\cdots$, $a_d\ne0$, $d$ odd and $d\ge5$. Put $\varphi=P_{g_0}$, where for a polynomial $\psi$ we write
\[
P_\psi(x,y,z)=\frac{\psi(x)+\psi(y)+\psi(z)+\psi(x+y+z)}{(x+y)(x+z)(y+z)}\in\F_q[x,y,z].
\]
The polynomial $\varphi$ has degree $d-3$ and leading form $a_dP_d$. For $a,b,c$ with $abc(a+b+c)\ne0$ one has the identity \cite{LR}
\begin{equation}\label{eq:inv}
\frac1a+\frac1b+\frac1c+\frac1{a+b+c}=\frac{(a+b)(a+c)(b+c)}{abc(a+b+c)} .
\end{equation}
Put
\[
F(x,y,z)=1+xyz(x+y+z)\,\varphi(x,y,z),\qquad\deg F=d+1 .
\]

\begin{lemma}\label{lem:F}
If $a,b,c\in\F_q$ satisfy $F(a,b,c)=0$, then $abc(a+b+c)\ne0$ and $f(a)+f(b)+f(c)+f(a+b+c)=0$.
\end{lemma}

\begin{proof}
If $abc(a+b+c)=0$ then $F(a,b,c)=1$. Otherwise $x^{q-2}=x^{-1}$ at the four points, the affine part contributes $0$, and \eqref{eq:inv} gives
\[
f(a)+f(b)+f(c)+f(a+b+c)=\frac{(a+b)(a+c)(b+c)}{abc(a+b+c)}\,F(a,b,c)=0. \qedhere
\]
\end{proof}

By Proposition~\ref{prop:AR} and Lemma~\ref{lem:F}, it suffices to find an $\F_q$-rational point outside $V$ of the surface
\[
Y:\quad F(x,y,z)=0,\quad F(x,y,t)=0\qquad(\subset\A^4).
\]

\begin{lemma}\label{lem:inv}
Let $h(s)=s(x+y+s)\varphi(x,y,s)\in\F_q[x,y,s]$, so that $F(x,y,z)=1+xy\,h(z)$. Then $h(s+x+y)=h(s)$, the polynomial $(t+z)(t+z+x+y)$ divides $h(t)+h(z)$, and
\[
G(x,y,z,t)=\frac{h(t)+h(z)}{(t+z)(t+z+x+y)}
\]
satisfies
\begin{equation}\label{eq:FG}
F(x,y,t)=F(x,y,z)+xy\,(t+z)(t+z+x+y)\,G(x,y,z,t).
\end{equation}
\end{lemma}

\begin{proof}
The substitution $s\mapsto s+x+y$ exchanges $g_0(s)$ and $g_0(x+y+s)$ in the numerator of $\varphi(x,y,s)$ and permutes the factors of its denominator $(x+y)(x+s)(y+s)$. Hence $\varphi(x,y,s)$ and $s(x+y+s)$ are invariant, and so is $h$. Therefore $h(t)+h(z)$ vanishes for $t=z$ and for $t=z+x+y$, and the product of these two distinct linear factors divides it.
\end{proof}

By \eqref{eq:FG},
\[
Y=\{t=z,\ F=0\}\cup\{t=x+y+z,\ F=0\}\cup Y',\qquad Y':\ F(x,y,z)=0,\ G(x,y,z,t)=0 .
\]
The first two pieces are copies of the surface studied in \cite{LR}; they lie in $V$, and their points correspond to trivial configurations. In particular, $Y$ is never absolutely irreducible. We shall find an absolutely irreducible component of $Y'$ which is defined over $\F_q$ and not contained in $V$.

\section{The section at infinity}\label{sec:infinity}

Let $F^h(x,y,z,u)$ and $G^h(x,y,z,t,u)$ be the homogenizations of $F$ and $G$, and let
\[
W=V(F^h,G^h)\subset\PP^4,\qquad W\cap\{u\ne0\}=Y'.
\]
We identify the hyperplane at infinity $H_\infty=\{u=0\}$ with $\PP^3$. The leading forms are
\[
F_\top=a_d\,xyz(x+y+z)\,P_d(x,y,z),\qquad G_\top=\frac{h_\top(t)+h_\top(z)}{(t+z)(t+z+x+y)},
\]
where $h_\top(s)=a_d\,s(x+y+s)P_d(x,y,s)$. Here $h_\top(t)+h_\top(z)$ is the leading form of $h(t)+h(z)$ provided it is nonzero, which follows from Lemma~\ref{lem:key}; so $G_\top$ is indeed the leading form of $G$.

\begin{lemma}\label{lem:key}
$G_\top(0,y,z,t)=a_d\,P_d(z,t,y+z)$. In particular, $\deg G=d-3$.
\end{lemma}

\begin{proof}
At $x=0$ we have $h_\top(s)=a_d\,(y^d+s^d+(y+s)^d)/y$, hence
\[
G_\top(0,y,z,t)=a_d\,\frac{z^d+t^d+(y+z)^d+(y+t)^d}{y\,(z+t)\,(y+z+t)} .
\]
With $(a,b,c)=(z,t,y+z)$ we have $a+b+c=y+t$ and $(a+b)(a+c)(b+c)=(z+t)\,y\,(y+z+t)$, so the right-hand side equals $a_dP_d(a,b,c)$.
\end{proof}

Let $\Pi=\{x=0,\ u=0\}\subset\PP^4$, the plane $\{x=0\}$ inside $H_\infty\cong\PP^3$, with coordinates $(y:z:t)$, and let
\[
\iota:\PP^2\to\Pi,\qquad(a:b:c)\mapsto(0:a+c:a:b:0),
\]
an isomorphism defined over $\F_2$ with inverse $a=z$, $b=t$, $c=y+z$. Lemma~\ref{lem:key} says that $G_\top\circ\iota=a_dP_d$. The seven linear forms $L$ defining $V$ are homogeneous in $x,y,z,t$ and do not involve $u$, so the projective closure $\overline V\subset\PP^4$ is the union of the seven hyperplanes $\{L=0\}$. Its trace on the plane $\Pi$ is therefore $\overline V\cap\Pi=\bigcup_L\{L\circ\iota=0\}$, where, under $\iota$, the seven forms become
\begin{equation}\label{eq:seven}
a+c,\ a,\ b,\ c,\ a+b+c,\ a+b,\ b+c
\end{equation}
(for $x+y$, $x+z$, $x+t$, $y+z$, $y+t$, $z+t$, $x+y+z+t$ respectively), that is, the seven $\F_2$-rational lines of $\PP^2$. The factors $y$, $z$, $x+y+z$ of $F_\top$ become $a+c$, $a$, $c$, and the factor $P_d(x,y,z)$ becomes the binary form $P_d(0,a+c,a)$, whose zero set is a union of lines through $(0:1:0)$.

\begin{lemma}\label{lem:Cd}
Let $d\ge5$ be odd. Then:
\begin{enumerate}
\item $P_d(1,0,0)=P_d(0,1,0)=P_d(0,0,1)=1$; in particular no component of $C_d$ passes through $(0:1:0)$;
\item none of the seven $\F_2$-rational lines is a component of $C_d$;
\item $P_d$ is squarefree.
\end{enumerate}
\end{lemma}

\begin{proof}
We use the identity
\begin{equation}\label{eq:star}
(a+b)(a+c)(b+c)\,P_d(a,b,c)=a^d+b^d+c^d+(a+b+c)^d .
\end{equation}

(1) Setting $a=0$ in \eqref{eq:star} gives $bc(b+c)P_d(0,b,c)=\sum_{k=1}^{d-1}\binom dk b^kc^{d-k}$. Dividing by $b$ and then setting $b=0$ yields $c^2P_d(0,0,c)=d\,c^{d-1}$, so $P_d(0,0,1)=1$ since $d$ is odd. The other values follow by symmetry.

(2) A line is a component of $C_d$ if and only if $P_d$ vanishes identically on it, so it suffices to exhibit a point of each line at which $P_d\ne0$. By (1), the points $(0:0:1)$, $(0:1:0)$, $(1:0:0)$ serve for the lines $\{a,b,a+b\}$, $\{a,c,a+c\}$, $\{b,c,b+c\}$ respectively. For $a+b+c$, Lemma~\ref{lem:inv} applied to $g_0=x^d$ gives $P_d(a,b,c)=P_d(a,b,a+b+c)$, so $P_d(1,0,1)=P_d(1,0,0)=1$.

(3) Suppose that $Q^2\mid P_d$ for some irreducible form $Q$. Then $Q$ divides each partial derivative of the left-hand side of \eqref{eq:star}, hence of the right-hand side. Put $s=a+b+c$. Since $d$ is odd, these partial derivatives are $a^{d-1}+s^{d-1}$, $b^{d-1}+s^{d-1}$ and $c^{d-1}+s^{d-1}$. Hence every point of the curve $\{Q=0\}$ satisfies $a^{d-1}=b^{d-1}=c^{d-1}$. At such a point $c\ne0$, since otherwise $a=b=c=0$. So $a/c$ and $b/c$ are $(d-1)$-th roots of unity, and $\{Q=0\}$ is finite, which is absurd for a curve.
\end{proof}

\begin{remark}
For even $d=2^je$ with $e$ odd, $P_d=\big((x+y)(x+z)(y+z)\big)^{2^j-1}P_e^{2^j}$ \cite[Lemma~2.2]{AMR}, so parts (2) and (3) fail. While for $d=3$, we have $P_3=1$ and  thus $C_3=\emptyset$.
\end{remark}

\section{An absolutely irreducible component}\label{sec:component}

\begin{theorem}\label{thm:comp}
Let $d\ge5$ be odd and assume $(\mathrm H_q)$. Then $Y'$ has an absolutely irreducible component $Y_1$ which is defined over $\F_q$, has dimension $2$ and degree at most $(d+1)(d-3)$, and is not contained in $V$.
\end{theorem}

The idea of the proof is as follows. We choose a curve $C_\infty\subset H_\infty$ lying on $W$ and compute the local ring of $W$ along $C_\infty$. The successive quotients
\[
\cO_{\PP^4,C_\infty}\ \to\ \cO_{H_\infty,C_\infty}\ \to\ \cO_{\Pi,C_\infty}\ \to\ \kappa(C_\infty)
\]
have dimensions $3,2,1,0$, and we show that $W$ is cut out near $C_\infty$ in such a way that its local ring is a DVR. Hence exactly one component of $W$ passes through $C_\infty$, and Frobenius must fix it.

\begin{proof}
\emph{Step 1 (the curve and a chart).} Let $Q$ be an absolutely irreducible factor of $P_d$ defined over $\F_q$, let $C=\{Q=0\}\subset\PP^2$, and let $C_\infty=\iota(C)$, an irreducible curve defined over $\F_q$. By Lemma~\ref{lem:Cd}(2), $C\ne\{b=0\}$, so the coordinate $t$ does not vanish identically on $C_\infty$ and we may work in the chart $\{t\ne0\}$, which we identify with $\A^4$ by setting $t=1$. To keep the notation light we keep the letters $x,y,z,u$ for the affine coordinates of this chart (that is, $x$ stands for $x/t$, and so on), so that its coordinate ring is $B=k[x,y,z,u]$. In this chart $H_\infty=\{u=0\}$, $\Pi=\{x=u=0\}$, and $C_\infty$ corresponds to the prime ideal
\[
\pp=(x,u,\widetilde Q),\qquad\widetilde Q(y,z)=Q(z,1,y+z),
\]
which is prime since $\widetilde Q$ is irreducible ($Q$ being irreducible and not divisible by $b$). The variety $W$ is defined by $f_1=F^h(x,y,z,u)$ and $f_2=G^h(x,y,z,1,u)$, whose reductions modulo $u$ are $F_\top(x,y,z)$ and $G_\top(x,y,z,1)$. Let $\cO=B_\pp$; its maximal ideal $\pp\cO$ is generated by $x,u,\widetilde Q$. We have $\dim\cO=\height\pp=3$. Indeed,
\[
0\subsetneq(x)\subsetneq(x,u)\subsetneq(x,u,\widetilde Q)=\pp
\]
is a chain of prime ideals of $B$, since the successive quotients $k[y,z,u]$, $k[y,z]$ and $k[y,z]/(\widetilde Q)$ are domains, so $\height\pp\ge3$; and $\height\pp\le3$ by Krull's height theorem (Theorem~\ref{thm:krull}), since $\pp$ is generated by three elements. (Geometrically, this is the chain $\A^4\supsetneq\{x=0\}\supsetneq\Pi\supsetneq C_\infty$, and $\dim\cO=4-1$ as in Theorem~\ref{thm:codim}.) As the maximal ideal of $\cO$ is generated by $\dim\cO=3$ elements, $\cO$ is regular. We check that $C_\infty\subset W$. Write $P_d=Q\cdot H$ with $H$ a form in $a,b,c$, and put $\widetilde H(y,z)=H(z,1,y+z)$. Since setting $x=0$ in a polynomial changes it by a multiple of $x$, Lemma~\ref{lem:key} with $t=1$ gives
\[
G_\top(x,y,z,1)\equiv G_\top(0,y,z,1)=a_d\,P_d(z,1,y+z)=a_d\,\widetilde Q\,\widetilde H\pmod x ,
\]
so $G_\top(x,y,z,1)\in(x,\widetilde Q)$. (The substitution $(a,b,c)=(z,1,y+z)$ is $\iota^{-1}$ written in the chart.) Since $G^h=G_\top+u\cdot(\text{lower-order terms})$, we get $f_2\in(x,\widetilde Q,u)=\pp$. Similarly $F^h=F_\top+u\cdot(\cdots)$ and $F_\top=a_d\,xyz(x+y+z)P_d(x,y,z)\in(x)$ give $f_1\in\pp$. Hence $f_1,f_2$ vanish on $C_\infty$, that is, $C_\infty\subset W$.

\emph{Step 2 (the section at infinity along $C_\infty$).} Let $R=\cO/(u)$, the local ring of $H_\infty$ along $C_\infty$. The factors $y$, $z$, $x+y+z$ of $F_\top$ restrict on $\Pi$ to $a+c$, $a$, $c$, which do not vanish identically on $C$ by Lemma~\ref{lem:Cd}(2); the factor $P_d(x,y,z)$ restricts to $P_d(0,a+c,a)$, which does not vanish identically on $C$ by Lemma~\ref{lem:Cd}(1). Hence these factors are units of $R$ and $(F_\top,G_\top)R=(x,G_\top)R$. Now $R/(x)=\cO_{\Pi,C_\infty}$ is a DVR with uniformizer $\widetilde Q$ (Lemma~\ref{lem:dvr}), and by Step~1 the image of $G_\top$ in $R/(x)$ is $a_d\,\widetilde Q\,\widetilde H$. We claim that $\widetilde Q\nmid\widetilde H$, so that $\widetilde H$ is a unit of $R/(x)$ and $G_\top$ is $\widetilde Q$ times a unit. Indeed, $Q\nmid H$ since $P_d$ is squarefree (Lemma~\ref{lem:Cd}(3)). Moreover, the map $M\mapsto M(z,1,y+z)$ is the composition of the linear change of variables $(a,c)\mapsto(z,y+z)$ with dehomogenization at $b=1$; dehomogenization is multiplicative, and it sends irreducible forms not divisible by $b$ to irreducible polynomials, distinct forms to distinct polynomials up to constants. All irreducible factors of $P_d$ are different from $b$ (Lemma~\ref{lem:Cd}(2)), so the factorization of $H$ into irreducible forms not equal to $Q$ dehomogenizes to a factorization of $\widetilde H$ into irreducible polynomials not associated to $\widetilde Q$. Therefore
\[
R/(F_\top,G_\top)=R/(x,\widetilde Q)=\kappa(C_\infty),
\]
a field. Geometrically: $C_\infty$ is a component of $W\cap H_\infty$, and $W\cap H_\infty$ is reduced along it.

\emph{Step 3 (the local ring of $W$ is a DVR).} Let $\cO_W=\cO/(f_1,f_2)$ be the local ring of $W$ along $C_\infty$, with maximal ideal $\m_W$. Since $\cO_W/(u)=R/(F_\top,G_\top)$ is a field, $\m_W=u\cO_W$ is principal. By Theorem~\ref{thm:krull}, $\dim\cO_W\ge\dim\cO-2=1$, and $\dim\cO_W\le1$ since $\m_W$ is principal. By Proposition~\ref{prop:regular}(2), $\cO_W$ is a DVR; in particular it is a domain and $u\ne0$ in $\cO_W$.

\emph{Step 4 (uniqueness).} By Proposition~\ref{prop:minprimes}, exactly one irreducible component $W_1$ of $W$ contains $C_\infty$, and $\cO_{W_1,C_\infty}=\cO_W$. By Theorem~\ref{thm:codim}, $\dim W_1=\dim C_\infty+1=2$. Moreover $W_1\not\subset H_\infty$, since otherwise $u$ would vanish in the domain $\cO_W$. Thus $Y_1=W_1\cap\{u\ne0\}$ is a dense open subset of $W_1$ and an absolutely irreducible component of $Y'$.

\emph{Step 5 (field of definition).} Since $F^h,G^h$ have coefficients in $\F_q$, the Frobenius $\sigma$ permutes the components of $W$ (Lemma~\ref{lem:descent}); since $C_\infty$ is defined over $\F_q$, $\sigma(W_1)$ is a component of $W$ containing $C_\infty$. By Step~4, $\sigma(W_1)=W_1$, so $W_1$ and $Y_1$ are defined over $\F_q$ (compare \cite[Lemma~2.1]{AMR}).

\emph{Step 6 (degree and position).} Since $\deg F^h=d+1$ and $\deg G^h=d-3$ (Lemma~\ref{lem:key}), Theorem~\ref{thm:bezout} gives $\deg Y_1=\deg W_1\le(d+1)(d-3)$. If $Y_1$ were contained in one of the seven hyperplanes $\{L=0\}$ of $V$, then its closure $W_1$ would be contained in the projective hyperplane $\{L=0\}\subset\PP^4$, hence $C_\infty\subset\{L=0\}\cap\Pi$, that is, $L\circ\iota$ would vanish on $C$; by \eqref{eq:seven}, $C$ would be one of the seven $\F_2$-rational lines, contradicting Lemma~\ref{lem:Cd}(2).
\end{proof}

\section{Proof of Theorems~\ref{thmA} and~\ref{thmB}}\label{sec:count}

\begin{proof}[Proof of Theorem~\ref{thmA}]
Let $Y_1$ be as in Theorem~\ref{thm:comp} and $D_1=\deg Y_1\le D$. Since $q>20D^{13/3}\ge6D_1^2$, Theorem~\ref{thm:pointcount}(1) with $r=2$ gives
\[
\#Y_1(\F_q)\ge q^2-(D_1-1)(D_1-2)q^{3/2}-5D_1^{13/3}q .
\]
For each hyperplane $H_i$ of $V$, $Y_1\cap H_i$ has dimension at most one and degree at most $D_1$ (Theorem~\ref{thm:bezout}), hence at most $D_1q$ rational points (Theorem~\ref{thm:pointcount}(2)). Therefore
\[
\#\big(Y_1(\F_q)\setminus V\big)\ge q^2-(D_1-1)(D_1-2)q^{3/2}-(5D_1^{13/3}+7D_1)q .
\]
Since $q>20D_1^{13/3}$, we have $(D_1-1)(D_1-2)q^{1/2}<D_1^2q^{1/2}<q/\sqrt{20}$ and $5D_1^{13/3}+7D_1\le12D_1^{13/3}<\frac{3}{5}q$, so the right-hand side is positive. Let $(x_0,x_1,x_2,x_4)\in Y_1(\F_q)\setminus V$. Then $F(x_0,x_1,x_2)=G(x_0,x_1,x_2,x_4)=0$, hence $F(x_0,x_1,x_4)=0$ by \eqref{eq:FG}, and Lemma~\ref{lem:F} and Proposition~\ref{prop:AR} give $\delta(f)\ge6$. Finally $D<d^2$, so $q>20d^{26/3}$ suffices.
\end{proof}

The following known results describe when hypothesis $(\mathrm H_q)$ holds.

\begin{theorem}[\cite{HM,JMW,JW,R11}]\label{thm:cases}
Let $d\ge5$ be odd.
\begin{enumerate}
\item If $d$ is neither a Gold nor a Kasami--Welch number, then $(\mathrm H_q)$ holds for every $q$.
\item If $d=2^k+1$ or $d=4^k-2^k+1$ with $k\ge2$, then $(\mathrm H_q)$ holds if and only if $\gcd(k,m)\ge2$.
\end{enumerate}
\end{theorem}

For the reader's convenience we recall where these statements come from. (1) By \cite{HM}, $P_d$ has an absolutely irreducible factor defined over $\F_2$; for $d\equiv3\pmod4$, $P_d$ is itself absolutely irreducible \cite{JMW}.
(2) For $d=2^k+1$, $P_d=\prod_{\alpha\in\F_{2^k}\setminus\F_2}(x+\alpha y+(\alpha+1)z)$; for $d=4^k-2^k+1$, $P_d=\prod_{\alpha\in\F_{2^k}\setminus\F_2}p_\alpha$, where $p_\alpha$ is absolutely irreducible and $p_\alpha(x,0,1)=(x+\alpha)^{2^k+1}$ \cite{JW,R11}. In both cases the factors are pairwise distinct and absolutely irreducible. Since $P_d$ has coefficients in $\F_2$, the Frobenius $\sigma$ permutes them, and the factor indexed by $\alpha$ is characterized by its restriction to $\{y=0\}$, namely $x+(\alpha+1)z$ in the Gold case and $(x+\alpha z)^{2^k+1}$ in the Kasami--Welch case. Hence $\sigma$ maps the factor indexed by $\alpha$ to the factor indexed by $\alpha^q$, so a factor is defined over $\F_q$ if and only if $\alpha\in\F_q\cap\F_{2^k}=\F_{2^{\gcd(k,m)}}$. Such an $\alpha\notin\F_2$ exists if and only if $\gcd(k,m)\ge2$.

\begin{proof}[Proof of Theorem~\ref{thmB}]
If $d$ is not exceptional, $(\mathrm H_{2^{mn}})$ holds for every $n$ by Theorem~\ref{thm:cases}(1). If $d=2^k+1$ or $d=4^k-2^k+1$ with $\gcd(k,m)\ge2$, then $\gcd(k,mn)\ge\gcd(k,m)\ge2$ for every $n$, so $(\mathrm H_{2^{mn}})$ holds by Theorem~\ref{thm:cases}(2). In both cases Theorem~\ref{thmA} applies as soon as $2^{mn}>20D^{13/3}$.
\end{proof}

Table~\ref{tab:thresholds} lists the resulting thresholds for small $d$.

\begin{table}[h]
\centering
\begin{tabular}{@{}l*{10}{c}@{}}
\toprule
$d$ & 5 & 7 & 9 & 11 & 13 & 15 & 17 & 19 & 21 & 31\\
$D=(d+1)(d-3)$ & 12 & 32 & 60 & 96 & 140 & 192 & 252 & 320 & 396 & 896\\
$\delta\ge6$ for $m\ge$ & 20$^*$ & 26 & 30$^*$ & 33 & 36$^*$ & 38 & 39$^*$ & 41 & 42 & 47\\
\bottomrule
\end{tabular}
\caption{Values of $m$ from which Theorem~\ref{thmA} applies. $^*$Gold or Kasami--Welch degree, with $k=2,3,2,4$ for $d=5,9,13,17$; Theorem~\ref{thmA} then requires both the bound on $m$ and $\gcd(k,m)\ge2$ (for instance, $m\ge40$ with $m$ even for $d=17$).}\label{tab:thresholds}
\end{table}

\section{Degrees three and five}\label{sec:small}

In this section we treat the functions $x^{q-2}+g(x)$ with $\deg g\le5$. As mention above, the differential uniformity does not change if an affine function is added, and the monomials of degree $0,1,2,4$ are affine. Hence it suffices to consider
\[
f(x)=x^{q-2}+ax^5+bx^3,\qquad a,b\in\F_q ,
\]
and we do so throughout this section. We write $\chi(z)=(-1)^{\Tr(z)}$, where $\Tr$ is the absolute trace defined in Section~\ref{sec:intro}. Recall that $\Tr(z^2)=\Tr(z)$ and $\Tr(1)\equiv m\pmod2$. Since $\chi(z)=1$ if $\Tr(z)=0$ and $\chi(z)=-1$ otherwise, the function $\frac{1+\chi(z)}{2}$ is the indicator function of the condition $\Tr(z)=0$. We shall use this repeatedly to count elements satisfying trace conditions. For a finite set $S$ and functions $R_1,\dots,R_k$ on $S$,
\begin{equation}\label{eq:indicator}
\#\{z\in S:\ \Tr(R_1(z))=\dots=\Tr(R_k(z))=0\}=\frac1{2^k}\sum_{z\in S}\prod_{i=1}^k\big(1+\chi(R_i(z))\big).
\end{equation}

%\subsection{Reduction to an equation in $w$}

\begin{lemma}\label{lem:w}
Let $\alpha\in\F_q^*$, $x\in\F_q\setminus\{0,\alpha\}$ and $w=x^2+\alpha x$. Then $w\ne0$ and
\[
x^{-1}+(x+\alpha)^{-1}=\frac\alpha w,\quad x^3+(x+\alpha)^3=\alpha w+\alpha^3,\quad x^5+(x+\alpha)^5=\alpha(w^2+\alpha^2w)+\alpha^5 .
\]
Moreover, $x\mapsto x^2+\alpha x$ is two-to-one from $\F_q\setminus\{0,\alpha\}$ onto $\{w\in\F_q^*:\Tr(w/\alpha^2)=0\}$.
\end{lemma}

\begin{proof}
The identities follow from $(x+\alpha)^3+x^3=\alpha x^2+\alpha^2x+\alpha^3$, $(x+\alpha)^5+x^5=\alpha x^4+\alpha^4x+\alpha^5$ and $w^2+\alpha^2w=x^4+\alpha^3x$. Writing $x=\alpha t$, the equation $x^2+\alpha x=w$ becomes $t^2+t=w/\alpha^2$, which has two solutions in $\F_q$ if $\Tr(w/\alpha^2)=0$ and none otherwise; the two solutions $x$, $x+\alpha$ differ from $0,\alpha$ if and only if $w\ne0$.
\end{proof}

Put $K(\alpha)=a\alpha^5+b\alpha^3$ and $E(w)=w^{-1}+aw^2+(a\alpha^2+b)w$. By Lemma~\ref{lem:w}, $f(x)+f(x+\alpha)=\alpha E(w)+K(\alpha)$ for $x\ne0,\alpha$ and $w=x^2+\alpha x$, while $f(0)+f(\alpha)=f(\alpha)=\alpha\cdot\alpha^{-2}+K(\alpha)$. This gives the following counting rule.

\begin{corollary}\label{cor:countrule}
For $\alpha\in\F_q^*$ and $\gamma\in\F_q$,
\[
\#\{x:\ f(x)+f(x+\alpha)=\alpha\gamma+K(\alpha)\}=2\,\#\{w\in\F_q^*:\ E(w)=\gamma,\ \Tr(w/\alpha^2)=0\}+2\,[\gamma=\alpha^{-2}].
\]
The equation $E(w)=\gamma$ is equivalent to
\begin{equation}\label{eq:cubic}
a\,w^3+(a\alpha^2+b)\,w^2+\gamma\,w+1=0 .
\end{equation}
%We call $\gamma=\alpha^{-2}$ the \emph{special} value.
\end{corollary}

%\subsection{Weil bounds}
We recall the following bounds for character sums.

\begin{lemma}\label{lem:weil}
~
\begin{enumerate}
\item \cite[Thm.~5.38]{LN} If $P\in\F_q[z]$ has degree $n$ with $\gcd(n,q)=1$, then $\big|\sum_{z\in\F_q}\chi(P(z))\big|\le(n-1)\sqrt q$. In particular, $\big|\sum_{y\in\F_q}\chi(\lambda y^3)\big|\le2\sqrt q$ for $\lambda\in\F_q^*$.
\item \cite[Thm.~5.45]{LN} The Kloosterman sum $\mathcal K=\sum_{z\in\F_q^*}\chi(z+1/z)$ satisfies $|\mathcal K|\le2\sqrt q$.
\item \cite[Thm.~2]{MM} Let $R=\Phi/\Psi\in\F_q(z)$ in lowest terms, with $\deg\Phi\le\deg\Psi$ and $R\ne h^2+h$ for every $h\in\Fb(z)$, and let $s$ be the number of distinct roots of $\Psi$ in $\Fb$. Then
\[
\Big|\sum_{z\in\F_q,\ \Psi(z)\ne0}\chi(R(z))\Big|\le\big(\deg\Psi+s-2\big)\sqrt q+1 .
\]
\end{enumerate}
\end{lemma}

\begin{remark}\label{rm:poles}
    The hypothesis $R\ne h^2+h$ in (3) holds whenever $R$ has a simple pole, since $h^2+h$ has only poles of even order.
\end{remark}

\subsection{Degree three}

We consider $f(x)=x^{q-2}+bx^3$. For $c\in\F_q^*$, the function $c\,f(cx)=x^{q-2}+bc^4x^3$ has the same differential uniformity as $f$. Since $c\mapsto c^4$ is a bijection of $\F_q^*$, we may assume $b=1$.

\begin{theorem}\label{thm:d3}
Let $f(x)=x^{q-2}+x^3$. Then $\delta(f)\le6$, and $\delta(f)=6$ for $m\ge4$. More precisely, the number $N$ of $v\in\F_q\setminus\F_2$ with $\Tr(1/v)=\Tr(1/(v+1))=0$ is
\[
N=\frac{q-5-2(-1)^m+\mathcal K}{4},
\]
and each such $v$ yields six solutions of $f(x)+f(x+\alpha)=f(\alpha)$ with $\alpha=(v(v+1))^{1/4}$.
\end{theorem}
\begin{proof}
By Corollary~\ref{cor:countrule}, we must count the solutions of $f(x)+f(x+\alpha)=\alpha\gamma+K(\alpha)$ for $\alpha\in\F_q^*$ and $\gamma\in\F_q$. Here $E(w)=w+w^{-1}$ and \eqref{eq:cubic} is the quadratic $w^2+\gamma w+1=0$, so Corollary~\ref{cor:countrule} gives at most $2\cdot2+2=6$ solutions, and at most $4$ unless $\gamma=\alpha^{-2}$. In that case \eqref{eq:cubic} is $w^2+\alpha^{-2}w+1=0$.

Substituting $w=v/\alpha^2$, the equation becomes $v^2+v=\alpha^4$, which admits two roots $v$, $v+1$, whenever $\Tr(\alpha)=0$. As $v(v+1)=\alpha^4$, the trace conditions $\Tr(v/\alpha^4)=\Tr((v+1)/\alpha^4)=0$ read $\Tr(1/(v+1))=\Tr(1/v)=0$. Conversely, for each such $v\notin\F_2$ the choice $\alpha=(v(v+1))^{1/4}$ yields the six solutions $0$, $\alpha$ and the four $x$ with $x^2+\alpha x\in\{v/\alpha^2,(v+1)/\alpha^2\}$.

By \eqref{eq:indicator} with $k=2$, the number of such $v$'s is given by
\[
N=\frac14\sum_{v\notin\F_2}\big(1+\chi(1/v)\big)\big(1+\chi(1/(v+1))\big).
\]
We have $\sum_{v\notin\F_2}\chi(1/v)=\sum_{v\notin\F_2}\chi(1/(v+1))=-1-(-1)^m$. Moreover, substituting $v=z/(z+1)$, which is a bijection of $\F_q\setminus\F_2$, we have $
\frac 1 v+\frac 1{v+1}=z+\frac 1 z$, so 
\[
\sum_{v\notin\F_2}\chi\left(\frac1{v}+\frac 1{v+1}\right)=\sum_{z\notin\F_2}\chi\left(z+\frac 1 z\right)=-1+\mathcal K .
\]
This gives the formula for $N$. Since $|\mathcal K|\le2\sqrt q$ by Lemma~\ref{lem:weil}(2), we get $4N\ge q-7-2\sqrt q>0$ for $q\ge16$. For $m=3$, a direct computation gives $\delta(f)=4$.
\end{proof}

\begin{remark}
For $d=3$ the residual surface $Y'$ of Section~\ref{sec:variety} is empty, because $\varphi$ is constant and hence $G=b$. Accordingly, every six-point configuration found above contains the two points $0$ and $\alpha$ where $x^{q-2}\ne x^{-1}$.
\end{remark}

\subsection{Degree five without cubic term}

\begin{theorem}\label{thm:d5a}
Let $a\in\F_q^*$ and $f=x^{q-2}+ax^5$. Then $\delta(f)\le6$; moreover $\delta(f)=4$ if $m\ge3$ is odd, and $\delta(f)=6$ if $m\ge6$ is even.
\end{theorem}

\begin{proof}
We count the solutions of $f(x)+f(x+\alpha)=\alpha\gamma+K(\alpha)$ using Corollary~\ref{cor:countrule}, with $b=0$. Substituting $w=\alpha^2s$, the trace condition becomes $\Tr(s)=0$ and \eqref{eq:cubic} becomes
\begin{equation}\label{eq:cubic-s}
s^3+s^2+\frac{\gamma}{a\alpha^4}\,s+\frac1{a\alpha^6}=0,
\end{equation}
whose roots $s_1,s_2,s_3\in\Fb$ satisfy $s_1+s_2+s_3=1$.

For $\gamma\ne \alpha^{-2}$ there are at most three roots, hence at most $6$ solutions. If $m$ is odd and the three roots are distinct and lie in $\F_q$, then $\sum\Tr(s_i)=\Tr(1)=1$, so at most two of them have trace $0$; if $s_1,s_2,s_3$ are not distinct, at most two distinct roots lie in $\F_q$. Hence at most $4$ solutions for $m$ odd.

For $\gamma=\alpha^{-2}$, let $c=1/(a\alpha^6)$. Then, \eqref{eq:cubic-s} is $(s+1)(s^2+c)=0$, with roots $1$ and $\sqrt c$. The solutions are $0$ and $\alpha$, two more coming from $s=1$ if and only if $\Tr(1)=0$, and two more coming from $s=\sqrt c$ if and only if $\Tr(\sqrt c)=0$ and $\sqrt c\ne1$. Hence at most $6$, and at most $4$ for $m$ odd. This proves $\delta(f)\le6$, and $\delta(f)\le4$ for $m$ odd.

Let $m\ge3$ be odd. Then $\gcd(3,q-1)=1$, so $\alpha\mapsto\sqrt c=a^{-1/2}\alpha^{-3}$ is a bijection of $\F_q^*$. Choosing $\alpha$ with $\sqrt c=\eta$, where $\eta\ne0$ and $\Tr(\eta)=0$, gives four solutions; hence $\delta(f)=4$.

Let $m\ge6$ be even. Then $\Tr(1)=0$ and it suffices to find $\alpha$ with $\eta=a^{-1/2}\alpha^{-3}$ satisfying $\Tr(\eta)=0$ and $\eta\ne1$. With $y=\alpha^{-1}$ and $\lambda'=a^{-1/2}$, the number of $y\in\F_q^*$ with $\Tr(\lambda'y^3)=0$ is, by \eqref{eq:indicator} with $k=1$,
\[
\tfrac12\Big(q-2+\sum_{y\in\F_q}\chi(\lambda'y^3)\Big)\ge\tfrac12(q-2-2\sqrt q),
\]
by Lemma~\ref{lem:weil}(1); this exceeds $3$, the maximal number of $y$ with $\lambda'y^3=1$, as soon as $q>16$.
\end{proof}

\subsection{Equivalence with the inverse function}

\begin{proposition}\label{prop:ccz}
Let $a\in\F_q^*$ and $f_a=x^{q-2}+ax^5$.
\begin{enumerate}
\item If $m$ is odd, all $f_a$, $a\in\F_q^*$, are linearly equivalent to $f_1$, and none of them is CCZ-equivalent to $x^{q-2}$.
\item If $m\ge6$ is even, no $f_a$ is CCZ-equivalent to $x^{q-2}$.
\item If $m=4$, then $f_a$ is CCZ-equivalent to $x^{q-2}$ if and only if $a$ is a cube in $\F_{16}^*$. In that case $f_a$ is EA-equivalent to $x^{q-2}$; explicitly, if $\omega\in\F_4\setminus\F_2$ and $L(x)=\omega^2x^2+\omega x^8$, then $L$ is a linear permutation of $\F_{16}$ and
\begin{equation}\label{eq:F16}
\big(x^{14}+x^5+x^8\big)\circ L=L\circ x^{14}.
\end{equation}
\end{enumerate}
\end{proposition}

\begin{proof}
(1) For $m$ odd, $\gcd(6,2^m-1)=1$, so there is $c$ with $ac^6=1$, and $c\,f_a(cx)=f_1(x)$. By Theorem~\ref{thm:d5a}, $\delta(f_a)=4$, while $\delta(x^{q-2})=2$ \cite{Ny}; since $\delta$ is a CCZ-invariant, the two functions are inequivalent. (2) Here $\delta(f_a)=6\ne4=\delta(x^{q-2})$. (3) For $m=4$ the map $c\mapsto c^6$ has image the subgroup of cubes of $\F_{16}^*$, of order $5$, so $f_a$ is linearly equivalent to $f_1$ when $a$ is a cube. Identity \eqref{eq:F16} is verified directly on the $16$ elements of $\F_{16}$, and it shows that $f_1+x^8=L\circ x^{14}\circ L^{-1}$, so $f_1$ is EA-equivalent to $x^{14}$. If $a$ is not a cube, a direct computation gives $\delta(f_a)=6\ne4$.
\end{proof}

\begin{remark}
Identity \eqref{eq:F16} was found by an exhaustive search over all decompositions $f_1=A_1\circ x^{14}\circ A_2+A_3$ with $A_3$ linear; it produces $60$ such decompositions, among them the one in \eqref{eq:F16}. The case $m=4$ is precisely the dimension excluded in K\"olsch's theorem \cite{Ko}, which states that for $m\ge5$ every function CCZ-equivalent to $x^{q-2}$ is EA-equivalent to it.
\end{remark}

\begin{remark}[Differential spectrum and nonlinearity for odd $m$]\label{rem:spectrum}
For $m\in\{3,5,7,9\}$, direct computation shows that the differential spectrum of $f_1$, counted over all pairs $(\alpha,\beta)\in\F_q^*\times\F_q$, is
\[
\omega_2=2^{2m-2},\qquad\omega_4=2^{m-2}\big(2^{m-1}-1\big),\qquad\omega_0=(q-1)q-\omega_2-\omega_4 ,
\]
and that the nonlinearity of $f_1$ is $0$, $6$, $44$ and $208$ respectively (against $2$, $10$, $54$ and $234$ for $x^{q-2}$). We conjecture that the formula for the differential spectrum holds for all odd $m\ge3$.
\end{remark}

\subsection{Degree five with cubic term}

\begin{theorem}\label{thm:d5b}
Let $a,b\in\F_q^*$ and $f=x^{q-2}+ax^5+bx^3$. Then $\delta(f)\le8$, and $\delta(f)\ge6$ for $m\ge4$.
\end{theorem}

\begin{proof}
The upper bound follows from Corollary~\ref{cor:countrule}, since \eqref{eq:cubic} has at most three roots.

 We look for $\alpha$ and $\gamma$ such that \eqref{eq:cubic} has three distinct roots $w_i=\alpha^2s_i\in\F_q^*$ with $\Tr(s_i)=0$. By Vieta's formulas, a cubic of the form \eqref{eq:cubic} with prescribed roots $w_1,w_2,w_3$ exists if and only if $w_1+w_2+w_3=\alpha^2+b/a$ and $w_1w_2w_3=1/a$, the coefficient $\gamma=a(w_1w_2+w_1w_3+w_2w_3)$ being then determined. Writing $\tau=s_1+s_2+s_3+1$, these conditions read $\alpha^2\tau=b/a$ and $\alpha^6s_1s_2s_3=1/a$. If $\tau\ne0$, the first one defines $\alpha=(b/(a\tau))^{1/2}$, and the second one becomes
\begin{equation}\label{eq:surf}
\lambda\,s_1s_2s_3=\tau^3,\qquad\lambda=b^3/a^2 .
\end{equation}
Hence it suffices to find pairwise distinct $s_1,s_2,s_3\in\F_q^*$ with $\Tr(s_i)=0$, $\tau\ne0$ and \eqref{eq:surf}.

 We now explain how to produce solutions of \eqref{eq:surf}. Put $\varepsilon=s_1+s_2+1$, so that $\tau=\varepsilon+s_3$. Equation \eqref{eq:surf} defines a cubic surface $\mathcal S$ in the affine space with coordinates $(s_1,s_2,s_3)$, and $\mathcal S$ contains the line
\[
\ell:\ s_3=0,\quad \varepsilon=0,
\]
since both sides of \eqref{eq:surf} vanish on $\ell$. A plane through a line contained in a cubic surface meets the surface in that line and a residual conic. The planes through $\ell$ are the planes $s_3=r\varepsilon$, $r\in\F_q$; on such a plane $\tau=(1+r)\varepsilon$, and \eqref{eq:surf} becomes $\lambda s_1s_2\,r\varepsilon=(1+r)^3\varepsilon^3$. Removing the factor $\varepsilon$, which corresponds to $\ell$, we obtain the conic
\[
\Gamma_r:\quad \lambda\,s_1s_2=\nu\,(s_1+s_2+1)^2,\qquad \nu=\frac{(1+r)^3}{r}.
\]
We take $r\in\F_q\setminus\F_2$, so that $\nu\ne0$ and $\tau=(1+r)\varepsilon\ne0$ whenever $\varepsilon\ne0$.

In characteristic $2$ the conic $\Gamma_r$ is easy to parametrize. The partial derivatives of its homogenized equation $\lambda XY+\nu(X+Y+Z)^2$ are $\lambda Y$, $\lambda X$ and $0$, so all its tangent lines pass through the point $X=Y=0$ (the \emph{nucleus} of the conic), which is the origin $s_1=s_2=0$. Consider therefore the lines through the origin, $s_2=\xi s_1$. Since every element of $\F_q$ is a square, we may write $\xi=\mu^2$, and on such a line the equation of $\Gamma_r$ becomes a perfect square:
\[
\lambda\mu^2s_1^2=\nu\big((1+\mu^2)s_1+1\big)^2 .
\]
Taking square roots (which is injective in characteristic $2$), this is equivalent to the linear equation $\sqrt\lambda\,\mu\,s_1=\sqrt\nu\,\big((1+\mu^2)s_1+1\big)$, whose solution is $s_1=1/\Delta(\mu)$ with
\[
\Delta(\mu)=\mu^2+\rho\mu+1,\qquad \rho=\Big(\frac\lambda\nu\Big)^{1/2}\ne0 .
\]
This leads to the following family: for $\mu\in\F_q$ with $\Delta(\mu)\ne0$, put
\[
s_1=\frac1\Delta,\qquad s_2=\frac{\mu^2}\Delta,\qquad s_3=\frac{r\rho\mu}\Delta .
\]
Conversely, these satisfy \eqref{eq:surf}: indeed $\varepsilon=s_1+s_2+1=\rho\mu/\Delta$, so $s_3=r\varepsilon$ and $\tau=(1+r)\varepsilon$; moreover $\varepsilon^2=\rho^2\mu^2/\Delta^2=(\lambda/\nu)s_1s_2$, hence
\[
\lambda s_1s_2s_3=\nu\varepsilon^2\cdot r\varepsilon=(1+r)^3\varepsilon^3=\tau^3 .
\]
The conditions $s_i\ne0$, $\tau\ne0$ and $s_i\ne s_j$ exclude at most the four values $\mu\in\{0,1,1/(r\rho),r\rho\}$.

 Let $N'$ be the number of $\mu$ with $\Delta(\mu)\ne0$ and $\Tr(s_1)=\Tr(s_2)=\Tr(s_3)=0$. 
 By \eqref{eq:indicator} with $k=3$, we have
 $$
N'=\sum_{\Delta(\mu)\ne0}\prod_{i=1}^3\frac{1+\chi(s_i)}{2}=\frac 1 8 \sum_{\Delta(\mu)\ne0}\prod_{i=1}^3{(1+\chi(s_i))}.
 $$
 
 Then, 
\[
N'=\frac18\Big(q-p+\sum_{\emptyset\ne J\subseteq\{1,2,3\}}\ \sum_{\Delta(\mu)\ne0}\chi\big(R_J(\mu)\big)\Big),\qquad R_J=\sum_{i\in J}s_i=\frac{N_J}{\Delta},
\]
where $p\le2$ is the number of roots of $\Delta$ in $\F_q$ and $N_J\in\{1,\mu^2,r\rho\mu,1+\mu^2,1+r\rho\mu,\mu^2+r\rho\mu,1+\mu^2+r\rho\mu\}$. Since $\rho\ne0$, $\Delta$ has two distinct roots, so each $R_J$ has at most two poles, all simple, and none at infinity. Moreover $R_J$ has at least one pole, otherwise $\Delta\mid N_J$, which, comparing degrees and constant terms, would force $\rho=0$ (for $N_J=1+\mu^2$) or $r=1$ (for $N_J=1+\mu^2+r\rho\mu$). In particular $R_J\ne h^2+h$ for every $h\in\Fb(\mu)$. Writing $R_J$ in lowest terms, its denominator $\Psi_J$ has degree $\le2$ and at most two distinct roots. If $\deg\Psi_J=2$, the inner sum is the sum of Lemma~\ref{lem:weil}(3) and is bounded by $2\sqrt q+1$. If $\deg\Psi_J=1$, the inner sum differs from the sum of Lemma~\ref{lem:weil}(3) by at most one term, so it is bounded by $(1+1-2)\sqrt q+1+1=2$. In all cases each inner sum is at most $2\sqrt q+1$ in absolute value, hence
\[
N'-4\ge\tfrac18\big(q-14\sqrt q-9\big)-4,
\]
which is positive for $q\ge512$.

For smaller fields, recall that $c\,f(cx)=x^{q-2}+ac^6x^5+bc^4x^3$ has the same differential uniformity as $f$ for every $c\in\F_q^*$, so we may assume $b=1$. A direct computation for $4\le m\le8$ (Table~\ref{tab:d5b}) shows $\delta\ge6$ in all cases.
\end{proof}

\begin{table}[h]
\centering
\begin{tabular}{@{}lccccc@{}}
\toprule
$m$ & 4 & 5 & 6 & 7 & 8\\ \midrule
number of $a\in\F_q^*$ with $\delta=6$ & 14 & 16 & 26 & 1 & 0\\
number of $a\in\F_q^*$ with $\delta=8$ & 1 & 15 & 37 & 126 & 255\\
\bottomrule
\end{tabular}
\caption{Differential uniformity of $x^{q-2}+ax^5+x^3$, $a\in\F_q^*$.}\label{tab:d5b}
\end{table}

\begin{proof}[Proof of Theorems~\ref{thmC} and~\ref{thmD}]
Since adding the affine function $A$ does not change the differential uniformity, Theorem~\ref{thmC} is Theorem~\ref{thm:d3}, and Theorem~\ref{thmD} combines Theorems~\ref{thm:d5a} and~\ref{thm:d5b} with Proposition~\ref{prop:ccz}(3) for $m=4$: if $a$ is a cube, $f_a$ is EA-equivalent to $x^{14}$, which has $\delta=4$, and otherwise $\delta(f_a)=6$.
\end{proof}

\section{Computations}\label{sec:comp}
Direct computation of $\delta(x^{2^m-2}+x^e)$ gives the following values. For odd exponents ($3\le m\le12$):
\begin{center}
\begin{tabular}{@{}lcccccccccc@{}}
\toprule
$m$ & 3&4&5&6&7&8&9&10&11&12\\ \midrule
$e=3$ & 4&6&6&6&6&6&6&6&6&6\\
$e=5$ & 4&4&4&6&4&6&4&6&4&6\\
$e=7$ & 4&6&6&10&8&10&8&10&8&10\\
$e=11$& 2&8&6&10&10&12&10&14&10&12\\
\bottomrule
\end{tabular}
\end{center}
The rows $e=3$ and $e=5$ agree with Theorems~\ref{thmC} and~\ref{thmD}. For $m=4$ and $g=ax^5$, both values $\delta=4$ and $\delta=6$ occur, depending on $a$.

For even exponents, which are not covered by Theorem~\ref{thmA}, we obtain ($5\le m\le12$, so that $e<q-1$ in all cases):
\begin{center}
\begin{tabular}{@{}lcccccccc@{}}
\toprule
$m$ & 5&6&7&8&9&10&11&12\\ \midrule
$e=6$  & 6&8&8&8&8&8&8&8\\
$e=10$ & 10&12&10&12&10&12&10&12\\
$e=12$ & 6&10&8&10&8&12&8&12\\
$e=14$ & 6&16&14&16&14&16&14&16\\
$e=18$ & 6&8&8&10&10&12&12&14\\
$e=20$ & 6&10&10&8&18&14&12&14\\
\bottomrule
\end{tabular}
\end{center}
In all these cases $\delta\ge6$, which supports the expectation that Theorem~\ref{thmB} also holds for even degrees.

We have also checked numerically the formula for $N$ in Theorem~\ref{thm:d3} for $4\le m\le14$, and the construction in the proof of Theorem~\ref{thm:d5b} for random $(a,b)$ and $m\in\{9,\dots,14,16\}$. Finally, $x^{q-2}+ax^5$ is never a permutation when $a$ is a cube in $\F_q^*$, since it is then linearly equivalent to $x^{q-2}+x^5$, which maps $0$ and $1$ to $0$; for $m\in\{4,6,8\}$ a direct computation shows that it is not a permutation for non-cubes $a$ either.
\section{Conclusion}\label{sec:remarks}

We have shown that the result of Leander and Rodier on APN functions of the form $x^{-1}+g(x)$ extends to differential uniformity $4$: if the degree $d$ of $g$ (after removing its affine part) is odd, $d\ge5$, and $d$ is either not a Gold or Kasami--Welch number or such a number with $\gcd(k,m)\ge2$, then $x^{-1}+g(x)$ is differentially $4$-uniform on only finitely many extensions of its field of definition (Theorems~\ref{thmA} and~\ref{thmB}). For $d\le5$ we argued directly (Theorems~\ref{thmC} and~\ref{thmD}). For the perturbations $bx^3$ and $ax^5$ we determined the differential uniformity exactly for every $m\ge3$; for the mixed perturbation $ax^5+bx^3$ with $b\ne0$ we obtained the bounds $6\le\delta\le8$ for $m\ge4$, without determining the exact value. In all these cases the results decide whether the function is differentially $4$-uniform. In particular $x^{-1}+ax^5$ is differentially $4$-uniform on every extension of odd degree, which shows that the condition $\gcd(k,m)\ge2$ for exceptional degrees cannot be removed. The geometric part of the paper is narrower than its APN counterpart \cite{LR}: even degrees and exceptional degrees with $\gcd(k,m)=1$ remain open.

\subsection{Open problems}
\begin{enumerate}
\item \emph{Constants.} The thresholds of Theorem~\ref{thmA} are far from optimal; for $d=5$ and $m$ even, $\delta\ge6$ already for $m\ge6$. We used the estimate of Cafure and Matera because $Y_1$ is only a component of a complete intersection; an estimate of Lang--Weil type with constant depending only on the degree and with a better exponent would give $q\gtrsim D^4\approx d^8$.
\item \emph{Even degrees.} If $d$ is even, every component of $C_d$ is multiple and the argument of Section~\ref{sec:component} fails. The computations above suggest that the conclusion of Theorem~\ref{thmB} still holds. One may try other hyperplane sections or adapt the methods of \cite{AMR,R4e}.
\item \emph{Gold and Kasami--Welch degrees with $\gcd(k,m)=1$.} As in the APN case \cite{AMR,R11}, one must take the lower-degree terms of $g$ into account. Theorem~\ref{thmD} shows that for $d=5$ the answer depends on these terms.
\item \emph{The mixed perturbation.} Table~\ref{tab:d5b} suggests that $\delta(x^{-1}+ax^5+bx^3)=8$ for all $a,b\ne0$ once $m\ge8$. Reaching $8$ solutions requires, in addition to the construction in the proof of Theorem~\ref{thm:d5b}, that $\gamma=\alpha^{-2}$; this cuts out a curve on the cubic surface \eqref{eq:surf}, and a Weil bound on this curve should give $\delta=8$ for large $m$.
\item \emph{The functions $x^{-1}+ax^5$.} Prove the formula for the differential spectrum of $x^{-1}+x^5$ observed in Remark~\ref{rem:spectrum} for all odd $m$, and determine its nonlinearity.
\end{enumerate}

\section*{Declaration of generative AI use}
The author used Claude (Anthropic) to improve the exposition, assist in checking mathematical arguments, and support the development of proofs based on ideas provided by the author. All mathematical results and proofs were reviewed and verified by the author, who takes full responsibility for the content of this manuscript.

\section*{Acknowledgements}
The research of M. Calderini was supported by the Italian Ministry of University and Research through the PRIN 2022 project (grant No. 2022RFAZCJ). The author is a member of the INdAM Research Group GNSAGA.

\end{document}